\documentclass[11pt]{article}
\usepackage[margin=1in]{geometry}
\usepackage{amsmath,amssymb,amsthm,mathtools}
\usepackage{authblk}
\usepackage{microtype}
\usepackage[hidelinks]{hyperref}

\newtheorem{theorem}{Theorem}[section]
\newtheorem{proposition}[theorem]{Proposition}
\newtheorem{corollary}[theorem]{Corollary}
\theoremstyle{definition}
\newtheorem{example}[theorem]{Example}
\theoremstyle{remark}
\newtheorem{remark}[theorem]{Remark}

\newcommand{\cP}{\mathcal P}
\newcommand{\Wg}{\operatorname{Wg}}
\newcommand{\E}{\mathbb E}
\newcommand{\ind}{\mathbf 1}
\newcommand{\fall}[2]{(#1)_{#2}}
\newcommand{\restr}[2]{#1\vert_{#2}}

\title{Moments of centered monomials in random permutation matrices}
\author[1]{Yanic Cardin\thanks{Email: \href{mailto:yanic.cardin@polymtl.ca}{\texttt{yanic.cardin@polymtl.ca}}}}
\author[2]{Beno{\^i}t Collins\thanks{Email: \href{mailto:collins.benoit.2r@kyoto-u.ac.jp}{\texttt{collins.benoit.2r@kyoto-u.ac.jp}}}}
\author[2]{Manasa Nagatsu\thanks{Email: \href{mailto:nagatsu.manasa.64s@st.kyoto-u.ac.jp}{\texttt{nagatsu.manasa.64s@st.kyoto-u.ac.jp}}}}
\affil[1]{Department of Engineering Physics, \'Ecole polytechnique de Montr\'eal,
Montr\'eal, QC H3T 1J4, Canada}
\affil[2]{Department of Mathematics, Graduate School of Science,
Kyoto University, Kyoto 606-8502, Japan}
\date{}

\begin{document}
\maketitle

\begin{abstract}
  We compare joint moments for a uniform $N\times N$ permutation matrix with the corresponding moments for independent Bernoulli variables of mean $1/N$.
  For $m$ entries in distinct rows and columns, each centered and then raised to an integer power of at least two, the ratio of the two moments tends to one exactly when $m=o(\sqrt N)$.

  For products of centered monomials, we derive a Weingarten expansion with nonnegative coefficients after extracting a common sign.
  We give uniform relative estimates for its block coefficients with nonzero leading terms.
  For a product of $k\geq2$ distinct centered diagonal entries, the ratio to the leading term tends to one exactly when $k=o(N^{1/3})$.
  When $k^3/N$ tends to a positive constant, we compute the limiting ratio for each parity.
\end{abstract}

\medskip
\noindent\textit{Keywords:} random permutation matrices, Weingarten calculus, centered moments, Bernoulli comparison, monotone transposition words.

\noindent\textit{MSC 2020:} 60B20, 15B52, 05A05.

\section{Introduction}

Let $S=(s_{ij})$ be a uniform $N\times N$ permutation matrix and write $[Z]=Z-\E Z$.
Each entry has the Bernoulli law of mean $1/N$.
Two distinct entries in the same row can never both be one, while two independent entries are both one with probability $N^{-2}$.
For entries in distinct rows and columns, how many centered powers of order at least two can we multiply while their joint moment remains asymptotic to its independent Bernoulli analogue?
Centering can also change the order of a moment.
For example, the covariance of $s_{11}s_{22}$ and $s_{33}s_{44}$ is a difference of two probabilities of order $N^{-4}$, yet it equals $4N^{-5}+O(N^{-6})$ (Example~\ref{ex:disjoint-pair}).
For Haar unitary matrices, \cite[Theorem~12]{BordenaveCollins2024} compares moments of centered monomials with their Gaussian counterparts.
Charles Bordenave and Wenbo Li asked us for a corresponding comparison for permutation matrices.
This question motivated the centered permutation formulas in \cite{CollinsNagatsu2026}.

Let $E$ be a matching, that is, a set of $m$ positions $e=(i,j)$ in distinct rows and distinct columns.
For integers $\ell_e\geq2$, put
\[
  g_N=\E\prod_{e\in E}[s_e]^{\ell_e},\qquad h_N=\E\prod_{e\in E}[X_e]^{\ell_e},
\]
where $s_e=s_{ij}$ and the $X_e$ are independent Bernoulli variables of mean $1/N$.
\begin{quote}
  \textbf{Theorem A} (Theorem~\ref{thm:uniform-bernoulli-comparison}).
  For $N\geq4$, $g_N\geq h_N>0$, and $g_N/h_N=\frac{N^m}{\fall{N}{m}}\bigl(1+O(m/N)\bigr)$ with an absolute implied constant.
  The ratio tends to one if and only if $m=o(\sqrt N)$, and to $e^{c^2/2}$ when $m/\sqrt N\to c$.
\end{quote}
Here $\fall{N}{m}=N(N-1)\cdots(N-m+1)$, and the factor $N^m/\fall{N}{m}$ comes from sampling columns without replacement.
Since $s_e$ takes only the values zero and one, $[s_e]^\ell=\alpha_\ell s_e+(-1/N)^\ell$.
In centered form this reads $[s_e]^\ell=\alpha_\ell[s_e]+\beta_\ell$, where $\beta_\ell=\E\bigl([X_e]^\ell\bigr)$.
Expanding in the $s_e$, factoring out the full-matching term, and bounding the terms from omitted edges gives the relative $O(m/N)$ error.
For $m=o(N)$ the full-matching term alone gives the asymptotic permutation moment.
For distinct entries of exponent one, the independent centered moment vanishes.
We then compare the permutation moment with its own leading term.

Block centering has a tensor interpretation.
The group average $P_r=\E S^{\otimes r}$ is the orthogonal projection onto the invariant tensors.
The restriction of $S^{\otimes r}$ to their orthogonal complement, extended by zero on the invariant space, has entries
\[
  \bigl(S^{\otimes r}-P_r\bigr)_{\mathbf i,\mathbf j}
  =\left[\prod_{a=1}^r s_{i_a j_a}\right].
\]
For $N\geq2$, ordered pairs have two orbits under simultaneous permutation, the diagonal and the off-diagonal.
Their indicator tensors span the invariant space, so $P_2$ has rank two, while $P_1^{\otimes2}$ has rank one.
In particular, block centering gives $[s_{11}s_{22}]$, whereas entrywise centering gives $[s_{11}][s_{22}]$.
For repeated factors, $[s_{ij}^{\,\ell}]=s_{ij}-1/N$ and $[s_{ij}]^\ell=(s_{ij}-1/N)^\ell$.

Expanding a product of $T$ centered blocks gives $2^T$ signed expectations, each computed by the Weingarten formula, and estimating the terms one by one loses the cancellation.
For Haar unitaries, these terms combine into a generalized Weingarten function whose expansion coefficients count monotone transposition factorizations up to a sign determined by the two index pairings \cite[Proposition~8 and Theorem~9]{BordenaveCollins2024}.

For permutation matrices, an analogous mechanism turns out to take place.
The ordinary Weingarten function of $\mathfrak S_N$ is an explicit M\"obius sum \cite{CollinsNagatsu2026}.
Theorem~\ref{thm:block-wg} gives the generalized function for a partition $\pi$ of the $K$ factor positions into centered blocks.
For a pair of index partitions $\sigma,\tau$, write $\sigma\wedge\tau$ and $\sigma\vee\tau$ for their meet and join in the refinement order, and $\#$ for the number of blocks.
\begin{quote}
  \textbf{Theorem B} (Theorem~\ref{thm:positive}).
  For $N\geq K$ and $\#\pi\geq2$, the sign of $\Wg_K[\pi](\sigma,\tau;N)$ is $(-1)^{\#\sigma+\#\tau}$.
  After extracting this sign, its coefficients count cyclic orders and weakly monotone transposition words on the blocks of refinements $\rho\leq\sigma\wedge\tau$.
  For each centered block that is a union of blocks of $\sigma\vee\tau$, some transposition must have one endpoint inside it and one outside.
  If there are $s$ such blocks, the leading power at fixed $K,\pi,\sigma,\tau$ is $N^{-\#(\sigma\wedge\tau)-\lceil s/2\rceil}$ (Corollary~\ref{cor:kernel-leading}).
\end{quote}

The block coefficient $H_N$ contributed by each refinement in Theorem~B is itself a moment.
Split a matching into sets $E_0,\ldots,E_s$ of sizes $b_0,\ldots,b_s$ and let $Z_t=\prod_{e\in E_t}s_e$, with $Z_0=1$ if $E_0$ is empty.
Then
\[
  H_N(b_0;b_1,\ldots,b_s)=\E\!\left(Z_0\prod_{t=1}^s[Z_t]\right).
\]
Expanding the brackets gives the defining formula \eqref{eq:H-def}, since the probability that all entries of a matching of size $q$ equal one is $1/\fall{N}{q}$.

\begin{quote}
  \textbf{Theorem C} (Corollaries~\ref{cor:block-uniform-relative} and~\ref{cor:singleton-sharp}, Theorem~\ref{thm:singleton-critical}).
  Put $Q=b_0+\sum_{t=1}^s b_t$, $d=\lceil s/2\rceil$ and $D=\max(s,1)Q^2$.
  On the lexicographically ordered matching, let $L_s$ count the weakly monotone transposition words of length $d$ that cross each of $E_1,\ldots,E_s$.
  If $Q\geq1$, $L_s>0$ and $48D<N$, then
  \[
    0\leq \frac{H_N(b_0;b_1,\ldots,b_s)}{L_s N^{-Q-d}}-1
    \leq \frac{48D}{N-48D}.
  \]
  For $k\geq2$ singleton blocks and empty base block, $D=k^3$ and the cubic dependence is sharp.
  If $k^3/N\to\lambda$, the ratio of $a_k(N)=\E\prod_{i=1}^k[s_{ii}]$ to its leading term tends to $\cosh x$ for even $k$ and to $\sinh(x)/x$ for odd $k$, where $x=2\sqrt\lambda/3$ and both limits are one at zero.
\end{quote}

For powers at least two, sampling columns without replacement gives the threshold $m\asymp\sqrt N$ in Theorem~A, while for first powers the cubic term in the logarithm of the singleton generating function gives the threshold $k\asymp N^{1/3}$ in Theorem~C.

This paper also develops the foundations of Weingarten calculus for permutation matrices.
Weingarten calculus goes back to \cite{Weingarten1978} and to integration over classical groups \cite{Collins2003,CollinsSniady2006}; the permutation case belongs to the set-partition calculus of \cite{BanicaSpeicher2009,BanicaCurranSpeicher2012}.
For the unitary group, Jucys--Murphy elements give monotone factorizations \cite{Novak2010,MatsumotoNovak2013}, and recursions give degree-uniform estimates \cite{CollinsMatsumoto2017,Nissim2025} and relate successive dimensions \cite{CollinsMatsumoto2026}.
The words in Theorem~\ref{thm:positive} are the weakly monotone words of the Jucys--Murphy expansion, with the product of transpositions left unrestricted and the block-crossing condition added.
Products of centered entries of permutation matrices occur in the non-backtracking trace method for random lifts \cite{Bordenave2020} and in strong asymptotic freeness on the orthogonal complement of the constant vector \cite{BordenaveCollins2019}.
For fixed degrees, cumulant bounds are available \cite{Feray2013,Feray2018}.

Section~\ref{sec:exact} gives the finite-$N$ moment formulas and the generalized Weingarten function, Section~\ref{sec:positive} gives its expansion in monotone transposition words, and Section~\ref{sec:uniform} gives the leading terms, the uniform estimates and the singleton transition.
Section~\ref{sec:probabilistic} gives the moment consequences and the proof of Theorem~A. Section~\ref{sec:nongeneric} treats conflicting and repeated entries and concludes with open questions.

\section{Block-centered moment formulas}
\label{sec:exact}

For $k\geq1$, write $[k]=\{1,\ldots,k\}$ and let $\cP(k)$ denote the set of partitions of $[k]$.
We follow the set-partition conventions of \cite[Section~2.1]{CollinsNagatsu2026}; for standard background on partition lattices and M\"obius inversion, see \cite{Stanley_MR1442260}.

\subsection{The matching formula}

Let $\mathbf g$ be uniformly distributed on $\mathfrak S_N$, and let $S=(s_{ij})_{1\leq i,j\leq N}$ be its permutation matrix, so that $s_{ij}=\mathbf 1_{\{\mathbf g(i)=j\}}$.
Fix $K\geq1$ and $\pi=\{B_1,\ldots,B_T\}\in\cP(K)$, where $T=\#\pi$, and set
\begin{align*}
  Z_t=\prod_{r\in B_t}s_{i_rj_r},\qquad [Z_t]=Z_t-\E Z_t.
\end{align*}
The blocks $B_t$ may have arbitrary sizes.
We write $\fall{N}{0}=1$ and $\fall{N}{q}=N(N-1)\cdots(N-q+1)$ for $q\geq1$.

An edge set $E\subset[N]\times[N]$ is called a \emph{matching} if no two distinct edges have the same first coordinate or the same second coordinate.
For example, $\{(1,2),(3,1)\}$ is a matching, while $\{(1,2),(1,3)\}$ and $\{(1,2),(3,2)\}$ are not.
Let $E_t$ be the set of distinct pairs $(i_r,j_r)$ with $r\in B_t$.
Repeated pairs are therefore collapsed before the matching condition is tested; this is consistent with the identity $s_{ij}^a=s_{ij}$.

For an edge set $E\subseteq[N]\times[N]$, define the probability $p_N(E)$ that $\mathbf g(i)=j$ for all $(i,j)\in E$ by
\[
  p_N(E)=
  \begin{cases}
    1/\fall{N}{|E|},& E\text{ is a matching},\\
    0,&\text{otherwise}.
  \end{cases}
\]
In particular $p_N(\varnothing)=1$.
Every matching in this definition has at most $N$ edges.

\begin{proposition}\label{prop:direct}
  For every $N,K\geq1$ and every block partition $\pi$,
  \begin{align}\label{eq:direct}
    \E\prod_{t=1}^T[Z_t]
    =\sum_{A\subseteq[T]}(-1)^{T-|A|}
    p_N\!\left(\bigcup_{t\in A}E_t\right)\prod_{t\notin A}p_N(E_t).
  \end{align}
\end{proposition}

\begin{proof}
  Expanding the centered factors gives
  \begin{align}\label{eq:boolean-centering}
    \E\prod_{t=1}^T[Z_t]
    =\sum_{A\subseteq[T]}(-1)^{T-|A|} \left(\E\prod_{t\in A}Z_t\right) \prod_{t\notin A}\E Z_t.
  \end{align}
  The product $\prod_{(i,j)\in E}s_{ij}$ indicates that the permutation realizes every assignment $i\mapsto j$ in $E$.
  A conflict makes this impossible, while a matching of size $q$ has exactly $(N-q)!$ extensions.
  Its expectation is therefore $p_N(E)$.
  In the first expectation in a summand of \eqref{eq:boolean-centering}, the relevant edge set is $\bigcup_{t\in A}E_t$, while the remaining expectations correspond to the individual sets $E_t$.
  Substitution gives \eqref{eq:direct}.
\end{proof}

In particular, if some $E_t$ is not a matching, then $Z_t=0$, so the whole centered moment vanishes.

\subsection{The generalized block-centered Weingarten function}

For the Weingarten formula, assume $N\geq K$ and retain the notation $\pi=\{B_1,\ldots,B_T\}$.
We order $\cP(K)$ by refinement: $\sigma\leq\tau$ means that every block of $\sigma$ is contained in a block of $\tau$.
We write $\#\sigma$ for the number of blocks, $\mu$ and $\zeta$ for the M\"obius and zeta functions of this lattice, and $\sigma\wedge\tau$ and $\sigma\vee\tau$ for its meet and join.
For $\mathbf i=(i_1,\ldots,i_K)$, let $\Pi_{\mathbf i}$ be the kernel partition defined by $r\sim_{\Pi_{\mathbf i}}r'$ if and only if $i_r=i_{r'}$; define $\Pi_{\mathbf j}$ similarly.

For $A\subseteq[T]$, define $\pi_A$ by merging all $B_t$ with $t\in A$ into one block and leaving the other blocks unchanged; for $A=\varnothing$, set $\pi_A=\pi$.
For $\sigma,\tau\in\cP(K)$, put
\begin{align}\label{eq:def-block-wg}
  \Wg_K[\pi](\sigma,\tau;N)
  &=\sum_{A\subseteq[T]}(-1)^{T-|A|}
  \ind_{\{\sigma\leq\pi_A,\ \tau\leq\pi_A\}}
  \prod_{C\in\pi_A}
  \Wg_{|C|}(\restr{\sigma}{C},\restr{\tau}{C};N),
\end{align}
where restrictions are relabeled in increasing order.
The ordinary permutation Weingarten function is given by \cite[Theorem~2.1]{CollinsNagatsu2026}
\begin{align}\label{eq:ordinary-wg}
  \Wg_K(\sigma,\tau;N)
  =\sum_{\rho\leq\sigma\wedge\tau}
  \frac{\mu(\rho,\sigma)\mu(\rho,\tau)}{\fall{N}{\#\rho}}.
\end{align}
For $\pi=\{\{1\},\ldots,\{K\}\}$, the function in \eqref{eq:def-block-wg} coincides with the centered permutation Weingarten function in \cite[Theorem~3.1]{CollinsNagatsu2026}.

The subscript $K$ counts factor positions, including repeated occurrences of the same entry.
We first illustrate this function with two positions.
\begin{example}
  For $N\geq2$, Equation~\eqref{eq:def-block-wg} gives
  \begin{align*}
    \Wg_2[\{\{1\},\{2\}\}]\left(\{\{1,2\}\},\{\{1,2\}\};N\right) &= \frac{1}{N-1},\\
    \Wg_2[\{\{1\},\{2\}\}]\left(\{\{1,2\}\},\{\{1\},\{2\}\};N\right) &= \frac{-1}{N \left(N - 1\right)},\\
    \Wg_2[\{\{1\},\{2\}\}]\left(\{\{1\},\{2\}\},\{\{1\},\{2\}\};N\right) &= \frac{1}{N^{2} \left(N - 1\right)}.
  \end{align*}
\end{example}

\begin{theorem}[Block-centered Weingarten formula]\label{thm:block-wg}
  For $N\geq K$ and arbitrary indices in $[N]$,
  \begin{align}\label{eq:block-wg}
    \E\prod_{t=1}^T\left[\prod_{r\in B_t}s_{i_rj_r}\right]
    =\sum_{\sigma,\tau\in\cP(K)}
    \Wg_K[\pi](\sigma,\tau;N)
    \zeta(\sigma,\Pi_{\mathbf i})\zeta(\tau,\Pi_{\mathbf j}).
  \end{align}
\end{theorem}

\begin{proof}
  For $A\subseteq[T]$, the definition of $\pi_A$ gives
  \begin{align*}
    \mathcal E_A:=\E\prod_{t\in A}Z_t\prod_{t\notin A}\E Z_t=\prod_{C\in\pi_A}\E\prod_{r\in C}s_{i_rj_r}.
  \end{align*}

  Apply \cite[Theorem~2.1]{CollinsNagatsu2026} to each factor, using $|C|\leq K\leq N$.
  The local partitions assemble uniquely into $\sigma,\tau\leq\pi_A$, and their zeta constraints are equivalent to $\sigma\leq\Pi_{\mathbf i}$ and $\tau\leq\Pi_{\mathbf j}$.
  Hence
  \begin{align}\label{eq:EA-weingarten}
    \mathcal E_A
    =\sum_{\substack{\sigma,\tau\in\cP(K)\\
    \sigma\leq\pi_A,\ \tau\leq\pi_A}}
    \left\{\prod_{C\in\pi_A}
    \Wg_{|C|}(\restr{\sigma}{C},\restr{\tau}{C};N)\right\}
    \zeta(\sigma,\Pi_{\mathbf i})
    \zeta(\tau,\Pi_{\mathbf j}).
  \end{align}
  Finally, substitute \eqref{eq:EA-weingarten} into \eqref{eq:boolean-centering} and interchange the finite sums over $A$ and $(\sigma,\tau)$.
  The coefficient of the two global zeta functions is exactly \eqref{eq:def-block-wg}, proving \eqref{eq:block-wg}.
\end{proof}

This is the permutation analogue of \cite[Proposition~8]{BordenaveCollins2024}.
\begin{example}\label{ex:disjoint-pair}
  For $N\geq4$, consider $\E\bigl([s_{11}s_{22}][s_{33}s_{44}]\bigr)$ with $\pi=\{\{1,2\},\{3,4\}\}$.
  All row indices and all column indices are distinct, so only the discrete partition pair $\sigma=\tau=\delta:=\{\{1\},\{2\},\{3\},\{4\}\}$ contributes.
  Thus
  \begin{align*}
    \E\bigl([s_{11}s_{22}][s_{33}s_{44}]\bigr)
    &=\Wg_4[\pi](\delta,\delta;N)
    =\frac{1}{\fall{N}{4}}-\frac{1}{\fall{N}{2}^{\,2}}\\
    &=\frac{2(2N-3)}{N^2(N-3)(N-2)(N-1)^2}
    =4N^{-5}+O(N^{-6}).
  \end{align*}
  The two terms in the difference both start at order $N^{-4}$.
  Centering cancels this order and leaves the leading term $4N^{-5}$.
\end{example}

\begin{example}\label{ex:shared-entry}
  Let $N\geq4$ and consider $\E\bigl([s_{11}s_{22}][s_{22}s_{33}]\bigr)$, with $\pi=\{\{1,2\},\{3,4\}\}$.
  There are four factor positions, even though there are only three distinct entries.
  The shared entry $s_{22}$ occupies positions $2$ and $3$, so
  \begin{equation*}
    \Pi_{\mathbf i}=\Pi_{\mathbf j}
    =\eta:=\{\{1\},\{2,3\},\{4\}\}.
  \end{equation*}
  The zeta factors in \eqref{eq:block-wg} require $\sigma,\tau\leq\eta$.
  Each of $\sigma$ and $\tau$ is therefore either $\eta$ or the discrete partition $\delta$, giving exactly four contributing pairs:
  \begin{align*}
    \Wg_4[\pi](\eta,\eta;N)&=\frac{1}{N(N-3)(N-1)},\\
    \Wg_4[\pi](\eta,\delta;N)=\Wg_4[\pi](\delta,\eta;N)&=-\frac{1}{N(N-3)(N-2)(N-1)},\\
    \Wg_4[\pi](\delta,\delta;N)&=\frac{2(2N-3)}{N^2(N-3)(N-2)(N-1)^2}.
  \end{align*}
  Summing the contributions from these Weingarten functions, we obtain
  \begin{align*}
    \E\bigl([s_{11}s_{22}][s_{22}s_{33}]\bigr) = \frac{N^{2} - 2 N + 2}{N^{2} \left(N - 2\right) \left(N - 1\right)^{2}}.
  \end{align*}
  This also follows by direct counting.
  Since $s_{22}^2=s_{22}$, the product of the two uncentered monomials is $s_{11}s_{22}s_{33}$.
  Hence
  \begin{align*}
    \E\bigl([s_{11}s_{22}][s_{22}s_{33}]\bigr)=\frac{1}{\fall{N}{3}}-\frac{1}{\fall{N}{2}^2},
  \end{align*}
  which agrees with the sum of the four Weingarten coefficients.
\end{example}

\begin{example}
  Since $s_{ii}^2=s_{ii}$, for $N\geq3$ we have
  \begin{align*}
    \E\bigl([s_{11}^2][s_{22}^2][s_{33}^2]\bigr)
    =\E\bigl([s_{11}][s_{22}][s_{33}]\bigr)
    &=\frac{1}{\fall{N}{3}}-\frac{3}{N\fall{N}{2}}+\frac{2}{N^3}\\
    &=\frac{4}{N^3(N-2)(N-1)}
    =4N^{-5}+O(N^{-6}).
  \end{align*}
  Centering the three squares thus gives the same moment as centering the three entries, with leading coefficient $4$.
\end{example}

The values in these examples can be checked symbolically with \textit{Haarpy}~0.1.2 \cite{cardin2026haarpy}.

\section{Monotone transposition words}
\label{sec:positive}

Estimating the terms of \eqref{eq:def-block-wg} separately loses the cancellation caused by centering.
We expand the generalized Weingarten function in $N^{-1}$ after extracting the sign $(-1)^{\#\sigma+\#\tau}$.
This extends the sign formula for singleton blocks in \cite[Theorem~3.6 and Corollary~3.7]{CollinsNagatsu2026}.

For integers $b_0\geq0$ and $b_1,\ldots,b_s\geq1$, put $Q=b_0+\sum_tb_t$ and assume $N>Q-1$.
Define
\begin{equation}\label{eq:H-def}
  H_N(b_0;b_1,\ldots,b_s)
  =\sum_{C\subseteq[s]}(-1)^{s-|C|}
  \frac{1}{\fall{N}{b_0+\sum_{t\in C}b_t}}
  \prod_{t\notin C}\frac{1}{\fall{N}{b_t}}.
\end{equation}
For $s=0$, this means $H_N(b_0;)=1/\fall{N}{b_0}$.

For integers $q\geq0$, define $F(q,z)=\prod_{j=0}^{q-1}(1-jz)^{-1}$.

Let $\Omega$ be a finite totally ordered set.
A \emph{weakly monotone transposition word} of length $g$ on $\Omega$ is a sequence
\begin{align*}
  w=((u_1,v_1),\ldots,(u_g,v_g)),\qquad
  u_\ell<v_\ell,\qquad v_1\leq\cdots\leq v_g.
\end{align*}
Write $\mathfrak M(\Omega,g)$ for the set of such words.
The empty word is the unique element of $\mathfrak M(\Omega,0)$.
This is the usual weak monotonicity appearing in the Jucys--Murphy expansion; see \cite[Theorem~3.1]{Novak2010} and \cite{MatsumotoNovak2013}.
Those expansions prescribe the product of the transpositions.
Here the product is unrestricted, and the words satisfy the block-crossing conditions below.

Consider an ordered set partition of $\Omega$,
\begin{align*}
  \mathcal D=(A_0,B_1,\ldots,B_s),\qquad |A_0|=b_0,\qquad |B_t|=b_t.
\end{align*}
The block $A_0$ is allowed to be empty.
Let $\mathfrak M^\circ(\mathcal D,g)$ be the set of words in $\mathfrak M(\Omega,g)$ such that each $B_t$, $t\in[s]$, is crossed by at least one transposition, meaning that the transposition has exactly one endpoint in $B_t$.

\begin{theorem}[Word expansion of $H_N$]
  \label{thm:H-words}
  For every ordered partition $\mathcal D$ with these block sizes, put $Q=b_0+\sum_tb_t$.
  For $N>Q-1$,
  \begin{align}\label{eq:H-words}
    H_N(b_0;b_1,\ldots,b_s)
    =N^{-Q}\sum_{g\geq0}
    |\mathfrak M^\circ(\mathcal D,g)|N^{-g}.
  \end{align}
\end{theorem}

\begin{proof}
  For $N>q-1$, the expansion
  \begin{align}
    F(q,N^{-1})=\frac{N^q}{\fall{N}{q}}&=\prod_{v=2}^q\sum_{m_v\geq0}(v-1)^{m_v}N^{-m_v}\notag\\
    &=\sum_{g\geq0}N^{-g}\sum_{2\leq v_1\leq\cdots\leq v_g\leq q}\prod_{\ell=1}^g(v_\ell-1)=\sum_{g\geq0}|\mathfrak M([q],g)|N^{-g}\label{eq:F-monotone}
  \end{align}
  follows by listing each $v$ with multiplicity $m_v$ in nondecreasing order.
  The last equality holds because, for each $v_\ell$, there are $v_\ell-1$ choices of $u_\ell$.

  For $C\subseteq[s]$, let $\mathcal D_C$ be the partition obtained by merging $A_0$ and the blocks $B_t$, $t\in C$, and leaving every $B_t$, $t\notin C$, separate.
  A word \emph{respects} $\mathcal D_C$ if every one of its transpositions is contained in a block of $\mathcal D_C$.
  Write $\mathfrak M_C$ for the set of words respecting $\mathcal D_C$.
  Transpositions in different blocks have distinct larger endpoints, so the monotone subsequences merge uniquely.
  Restricting words to the blocks and applying \eqref{eq:F-monotone} gives
  \begin{align*}
    \sum_{g\geq0}|\mathfrak M_C\cap\mathfrak M(\Omega,g)|N^{-g}=F\left(b_0+\sum_{t\in C}b_t,N^{-1}\right)\prod_{t\notin C}F(b_t,N^{-1}).
  \end{align*}
  These sets satisfy
  $\mathfrak M_C\cap\mathfrak M_{C'}=\mathfrak M_{C\cap C'}$.
  A letter joining distinct original blocks respects both mergers precisely when both endpoints lie in the part merged in each, hence in the merger for $C\cap C'$.
  Inclusion--exclusion inside the unrestricted set $\mathfrak M_{[s]}$ counts the words which do not respect $\mathcal D_{[s]\setminus\{t\}}$ for any $t\in[s]$, equivalently, those crossing every $B_t$.
  Thus
  \begin{align*}
    \sum_{g\geq0}|\mathfrak M^\circ(\mathcal D,g)|N^{-g}
    &=\sum_{C\subseteq[s]}(-1)^{s-|C|}
    F\left(b_0+\sum_{t\in C}b_t,N^{-1}\right)\prod_{t\notin C}F(b_t,N^{-1})\\
    &=N^QH_N(b_0;b_1,\ldots,b_s).
  \end{align*}
  Multiplying by $N^{-Q}$ gives \eqref{eq:H-words}.
\end{proof}

Since the left-hand side of \eqref{eq:H-words} depends only on the block sizes, uniqueness of the power series in $N^{-1}$ shows that each word count also depends only on these sizes.

Fix $\sigma,\tau$ and write
\begin{align*}
  \theta=\sigma\vee\tau,\qquad \kappa=\sigma\wedge\tau.
\end{align*}
Let $R=R_\pi(\theta)$ be the set of $t\in[T]$ for which some block of $\theta$ meets both $B_t$ and $B_t^c$.
Thus $t\in R$ exactly when $B_t$ is not a union of blocks of $\theta$.
Put $S_0=[T]\setminus R$ and $U_R=\cup_{t\in R}B_t$.
For $\rho\leq \kappa$, define
\begin{align}\label{eq:ab-def}
  b_{\rho,0}=\#(\restr{\rho}{U_R}),\qquad
  b_{\rho,t}=\#(\restr{\rho}{B_t})\quad(t\in S_0),
\end{align}
with $b_{\rho,0}=0$ when $R=\varnothing$.

For $h\geq0$, define
\begin{align}\label{eq:C-h}
  C_h^\pi(\sigma,\tau):=\sum_{\rho\leq \kappa}|\mu(\rho,\sigma)\mu(\rho,\tau)|\left|\mathfrak M^\circ\left(\mathcal D_\rho,h-\#\rho+\#\kappa\right)\right|,
\end{align}
where the alphabet of $\mathcal D_\rho$ is the set of blocks of $\rho$, ordered, for instance, by their least elements.
The base block of $\mathcal D_\rho$ consists of the blocks of $\rho$ contained in $U_R$, and the centered block for $t\in S_0$ consists of the blocks of $\rho$ contained in $B_t$.
A cardinality with negative word length means zero.

\begin{theorem}[Sign and expansion of the block-centered Weingarten function]\label{thm:positive}
  For $N\geq K$,
  \begin{align}
    \Wg_K[\pi](\sigma,\tau;N)
    &=\sum_{\rho\leq \kappa}\mu(\rho,\sigma)\mu(\rho,\tau)
    H_N\left(b_{\rho,0};(b_{\rho,t})_{t\in S_0}\right)\label{eq:positive1}\\
    &=(-1)^{\#\sigma+\#\tau}
    \sum_{\rho\leq \kappa}|\mu(\rho,\sigma)\mu(\rho,\tau)|
    H_N\left(b_{\rho,0};(b_{\rho,t})_{t\in S_0}\right).\label{eq:positive2}
  \end{align}
  This function also has the absolutely convergent expansion
  \begin{align}\label{eq:literal-unsigned}
    \Wg_K[\pi](\sigma,\tau;N)=(-1)^{\#\sigma+\#\tau}N^{-\#\kappa}\sum_{h\geq0}C_h^\pi(\sigma,\tau)N^{-h},\qquad C_h^\pi(\sigma,\tau)\in\mathbb Z_{\geq0}.
  \end{align}
  For $T=1$ it vanishes identically.
  For $T\geq2$ it is nonzero for every $\sigma,\tau$, with
  \begin{align*}
    \operatorname{sgn}\Wg_K[\pi](\sigma,\tau;N)=(-1)^{\#\sigma+\#\tau}.
  \end{align*}
\end{theorem}

\begin{proof}
  A block of $\theta$ meeting more than one $B_t$ meets only blocks indexed by $R$ and meets at least two of them.
  Thus $|R|\ne1$, $U_R$ is a union of $\theta$-blocks, and $\theta\leq\pi_A$ holds exactly when $R\subseteq A$, including for $|A|\leq1$.
  Insert \eqref{eq:ordinary-wg} in each factor of \eqref{eq:def-block-wg}.
  The M\"obius factors multiply over the blocks of $\pi_A$, so they become $\mu(\rho,\sigma)\mu(\rho,\tau)$.
  Write $A=R\cup C$ with $C\subseteq S_0$.
  Since no block of $\rho$ crosses the boundary of $B_t$ for $t\in S_0$, the merged set contributes the factor $1/\fall{N}{b_{\rho,0}+\sum_{t\in C}b_{\rho,t}}$, with value $1$ for $A=\varnothing$.
  This proves \eqref{eq:positive1}.
  The partition-lattice M\"obius formula \cite[Section~2.1]{CollinsNagatsu2026} gives the sign $(-1)^{\#\sigma+\#\tau}$ for the product, independently of $\rho$.
  Theorem~\ref{thm:H-words} gives the nonnegativity of each block coefficient and hence \eqref{eq:positive2}.
  Since $b_{\rho,0}+\sum_{t\in S_0}b_{\rho,t}=\#\rho$, substituting \eqref{eq:H-words} and setting $h=g+\#\rho-\#\kappa\geq0$ gives \eqref{eq:literal-unsigned} with the coefficients in \eqref{eq:C-h}.
  Absolute convergence follows from $\#\rho\leq K\leq N$ and the finiteness of the sum over $\rho$.
  For $T=1$ the sole centered block is the whole alphabet, so a crossing is impossible.
  For $T\geq2$, if there are at least two centered blocks, choose a transposition from each to another centered block and sort the letters by their larger endpoints.
  A single centered block can be joined to the nonempty base block (then $R\ne\varnothing$).
  With no centered blocks the empty word suffices.
  In every case \eqref{eq:positive2} has a strictly positive term after its sign is extracted.
\end{proof}

$|\mu(\rho,\sigma)|$ counts choices of one cyclic ordering of the $\rho$-blocks inside each block of $\sigma$, and similarly for $\tau$.
Consequently $C_h^\pi(\sigma,\tau)$ is itself the cardinality of a disjoint union of triples consisting of two such systems of cyclic orders and a block-crossing monotone word.

\section{Leading coefficients and uniform estimates}
\label{sec:uniform}
We first count the shortest words crossing all the required blocks.
We then count the extra letters in longer words to obtain a relative estimate uniform in the block sizes.
Define $L_s(b_0;b_1,\ldots,b_s)$ as follows:
\begin{align}
  L_0(b_0;)&=1,\notag \\
  L_{2r}(b_0;b_1,\ldots,b_{2r})
  &=(2r-1)!!\prod_{t=1}^{2r}b_t\qquad(r\geq1),\label{eq:Leven}\\
  L_1(b_0;b_1)&=b_0b_1,\notag \\
  L_{2r+1}(b_0;b_1,\ldots,b_{2r+1})
  &=\left(\prod_{t=1}^{2r+1}b_t\right)
  \left[(2r+1)!!b_0
  +(2r-3)!!\sum_{\substack{I\subseteq[2r+1]\\|I|=3}}
  \left(1+\sum_{i\in I}b_i\right)\right]
  \quad(r\geq1).\label{eq:Lodd}
\end{align}
Here $(-1)!!=1$.

\begin{proposition}
  \label{prop:shortest-words}
  If $s\neq1$ or $b_0>0$, the minimum length of a word crossing every centered block is $\lceil s/2\rceil$, and
  \begin{align*}
    |\mathfrak M^\circ(\mathcal D,\lceil s/2\rceil)|
    =L_s(b_0;b_1,\ldots,b_s).
  \end{align*}
  If $s=1$ and $b_0=0$, there are no block-crossing words of any length.
\end{proposition}

\begin{proof}
  One transposition can cross at most two centered blocks, so at least $\lceil s/2\rceil$ letters are necessary.
  For $s=0$, the empty word is the unique shortest word.
  For $s=1$, a crossing word exists if and only if $b_0>0$.
  A shortest such word has one letter joining $A_0$ to $B_1$, giving $b_0b_1$ choices.

  Let $s=2r$.
  Equality in the lower bound forces every letter to cross two centered blocks and every centered block to be crossed once.
  Thus the letters pair the centered blocks.
  There are $(2r-1)!!$ pairings and $\prod_tb_t$ choices of endpoints, giving \eqref{eq:Leven}.

  Let $s=2r+1\geq3$.
  A shortest word has $r+1$ letters.
  A letter crossing no centered block would leave only $2r$ available incidences.
  If one letter crosses only one centered block, it joins that block to $A_0$, and the remaining letters pair the other centered blocks.
  Summing over the choice of this block gives
  \begin{align*}
    \sum_{t=1}^{2r+1}b_0b_t(2r-1)!!\prod_{u\neq t}b_u
    =(2r+1)!!b_0\prod_{t=1}^{2r+1}b_t.
  \end{align*}
  Otherwise every letter joins two centered blocks.
  There are $2r+2$ incidences covering $2r+1$ blocks, so one block has degree two and the others have degree one.
  A repeated pair would give two blocks of degree two.
  The block-level graph therefore consists of a two-edge path and $r-1$ disjoint edges.

  Fix three blocks $X,Y,Z$ of sizes $p,q,\ell$.
  If $X$ is the central block of the path, choosing the two transpositions gives $p^2q\ell$ possibilities.
  A choice with distinct larger endpoints has one weakly monotone order, while a choice with equal larger endpoints has two.
  After summing over the three possible central blocks, the first orders contribute $pq\ell(p+q+\ell)$.
  The additional orders with equal larger endpoints contribute $pq\ell$: for each $(x,y,z)\in X\times Y\times Z$, the largest of $x,y,z$ is unique and specifies the central block and the common larger endpoint.
  Hence the number of two-letter weakly monotone paths on these blocks is
  $pq\ell(1+p+q+\ell).$
  Pairing the remaining blocks gives the second term in
  \eqref{eq:Lodd}.
\end{proof}

The absolutely convergent series in \eqref{eq:H-words} and Proposition~\ref{prop:shortest-words} give, for fixed $b_0,b_1,\ldots,b_s$,
\begin{align}\label{eq:H-asymptotic}
  H_N(b_0;b_1,\ldots,b_s)
  =L_s(b_0;b_1,\ldots,b_s)
  N^{-b_0-\sum_tb_t-\lceil s/2\rceil}
  \left(1+O(N^{-1})\right),
\end{align}
provided $L_s>0$.
If $s=1$ and $b_0=0$, then $H_N(0;b_1)=0$ identically.

\begin{corollary}
  \label{cor:kernel-leading}
  With $R$, $S_0$ and $b_{\rho,t}$ as in \eqref{eq:ab-def}, take $\rho=\kappa=\sigma\wedge\tau$.
  Write $s=|S_0|$, $b_0=b_{\kappa,0}$, and $b_t=b_{\kappa,t}$.
  For $T\geq2$,
  \begin{align}
    \Wg_K[\pi](\sigma,\tau;N)
    &=\mu(\kappa,\sigma)\mu(\kappa,\tau)
    L_s(b_0;(b_t)_{t\in S_0})
    N^{-\#\kappa-\lceil s/2\rceil}
    \left(1+O(N^{-1})\right).
    \label{eq:kernel-leading}
  \end{align}
  The error is for fixed $K,\pi,\sigma,\tau$.
\end{corollary}

\begin{proof}
  For $\rho=\kappa$, $b_{\rho,0}+\sum b_{\rho,t}=\#\kappa$.
  Every strict refinement $\rho<\kappa$ has at least one additional block and is therefore smaller by at least one power of $N$.
  Apply \eqref{eq:H-asymptotic} to \eqref{eq:positive1}.
\end{proof}

The example in \cite[Section~6]{CollinsNagatsu2026} illustrates why the fixed-degree approximation in Corollary~\ref{cor:kernel-leading} can fail when $K$ grows.
Take $\pi$ with two blocks and $\sigma=\tau=\hat 1$, where $\hat 1$ is the one-block partition of $[K]$.
Only the fully merged term survives in \eqref{eq:def-block-wg}, so the generalized function equals the ordinary one.
In \eqref{eq:ordinary-wg} the term $\rho=\hat 1$ gives the leading term $1/N$.
Each of the $2^{K-1}-1$ two-block refinements has $\mu(\rho,\hat 1)=-1$, and all terms contain the square of the M\"obius value.
Hence
\[
  \frac{\Wg_K[\pi](\hat 1,\hat 1;N)}{1/N}
  \geq 1+\frac{2^{K-1}-1}{N-1}.
\]
Along $N=2^{K-1}$, these refinements alone give a relative error of at least one for the full sum in \eqref{eq:positive2}, even though $K^3/N\to0$.

If every $B_t$ is a singleton, then $S_0$ is the set of singleton blocks of $\sigma\vee\tau$, $b_t=1$, and $b_0=\#(\sigma\wedge\tau)-|S_0|$.
Thus \eqref{eq:kernel-leading} recovers the singleton leading terms of \cite[Proposition~4.1]{CollinsNagatsu2026}.

\begin{example}
  Return to Example~\ref{ex:shared-entry}, with $\pi=\{\{1,2\},\{3,4\}\}$, $\eta=\{\{1\},\{2,3\},\{4\}\}$ and $\delta$ the discrete partition.
  For $(\eta,\eta)$ we have $\sigma\vee\tau=\sigma\wedge\tau=\eta$.
  The block $\{2,3\}$ meets both $B_1$ and $B_2$, so $R=\{1,2\}$ and $s=0$.
  The empty word on the three blocks of $\eta$ gives the leading term $+N^{-3}$, with sign $(-1)^{3+3}$.
  For $(\eta,\delta)$ we have $\sigma\wedge\tau=\delta$ and $\sigma\vee\tau=\eta$, so again $s=0$, and $\mu(\delta,\eta)=-1$ gives $-N^{-4}(1+O(N^{-1}))$, with sign $(-1)^{3+4}$.
  For $(\delta,\delta)$ both the meet and the join are $\delta$, so $R=\varnothing$, $s=2$, $b_0=0$, $b_1=b_2=2$ and $L_2=4$.
  The Weingarten function is $+4N^{-5}(1+O(N^{-1}))$.
  These are the leading terms of the exact values in Example~\ref{ex:shared-entry}.
\end{example}

The word expansion also gives estimates uniform in all block sizes.
Write $h_g(x_1,\ldots,x_m)$ for the complete homogeneous symmetric polynomial.
Formula \eqref{eq:F-monotone} says more precisely that
\begin{align*}
  |\mathfrak M([Q],g)|=h_g(1,2,\ldots,Q-1).
\end{align*}
For $Q\geq1$ this is the Stirling number of the second kind $\bigl\{\begin{smallmatrix}g+Q-1\\Q-1\end{smallmatrix}\bigr\}$, by its ordinary generating function $\prod_{j=1}^{Q-1}(1-jz)^{-1}$.
Multiplying $h_g$ by the sum of its variables and evaluating at $1,\ldots,Q-1$ gives
\begin{align}\label{eq:h-ratio}
  h_{g+1}(1,\ldots,Q-1)\leq\binom Q2 h_g(1,\ldots,Q-1).
\end{align}
Every monomial occurring in $h_{g+1}$ is obtained at least once by multiplying a monomial of degree $g$ by one of the variables.

\begin{proposition}
  \label{prop:H-uniform}
  Put $Q=b_0+\sum_tb_t$, $d=\lceil s/2\rceil$, and $y=\binom Q2/N$.
  If $y<1$, then
  \begin{align}\label{eq:H-uniform}
    0\leq H_N(b_0;b_1,\ldots,b_s)
    \leq N^{-Q-d}
    \frac{h_d(1,\ldots,Q-1)}{1-y}.
  \end{align}
  For $s=1$ and $b_0=0$, the left-hand side is identically zero.
\end{proposition}

\begin{proof}
  There are no admissible words of length below $d$.
  If $g\geq d$, then $|\mathfrak M^\circ(\mathcal D,g)|\leq h_g(1,\ldots,Q-1)$.
  Iterate \eqref{eq:h-ratio} and sum the resulting geometric series in \eqref{eq:H-words}.
\end{proof}

\begin{corollary}
  Assume $N\geq K$.
  Let $s=|S_0|$ and $d=\lceil s/2\rceil$.
  If $y_K=K(K-1)/(2N)<1$, then
  \begin{align*}
    |\Wg_K[\pi](\sigma,\tau;N)|
    \leq |\Wg_K(\sigma,\tau;N)|
    \frac{y_K^d}{1-y_K}.
  \end{align*}
\end{corollary}

\begin{proof}
  Apply \eqref{eq:H-uniform} to each $\rho$ in \eqref{eq:positive2}, using $b_{\rho,0}+\sum_tb_{\rho,t}=\#\rho\leq K$ and $h_d(1,\ldots,\#\rho-1)\leq\binom{\#\rho}{2}^d$.
  Finally,
  \begin{align*}
    \sum_{\rho\leq \kappa}|\mu(\rho,\sigma)\mu(\rho,\tau)|N^{-\#\rho}
    \leq|\Wg_K(\sigma,\tau;N)|,
  \end{align*}
  because the ordinary permutation Weingarten expansion has constant sign and $N^{-q}\leq1/\fall{N}{q}$.
\end{proof}

Proposition~\ref{prop:H-uniform} gives an absolute bound when $Q(Q-1)<2N$.
Keeping the block-crossing constraint at every word length gives a relative estimate uniform over the block sizes.

\begin{proposition}
  \label{prop:block-crossing-bound}
  Put $Q=b_0+\sum_{t=1}^sb_t$, $d=\lceil s/2\rceil$ and $D=\max(s,1)Q^2$, and assume $Q\geq1$.
  For every $j\geq0$,
  \begin{align}
    |\mathfrak M^\circ(\mathcal D,d+j)|
    \leq L_s(b_0;b_1,\ldots,b_s)(48D)^j.
    \label{eq:block-crossing-bound}
  \end{align}
  This includes $s=1$ and $b_0=0$, in which case both sides vanish.
\end{proposition}

\begin{proof}
  For $j=0$, the claim is Proposition~\ref{prop:shortest-words}.
  Suppose first that $s\geq2$ and $j\geq1$.
  We mark one crossing letter for each centered block, count the marked subword, and then insert the unmarked letters.
  For every $w\in\mathfrak M^\circ(\mathcal D,d+j)$, consider all maps $\phi:[s]\to[d+j]$ such that the letter at position $\phi(t)$ crosses $B_t$.
  At least one such map exists, so it is enough to bound the number of pairs $(w,\phi)$.

  Since a transposition crosses at most two centered blocks,
  $|\phi^{-1}(\ell)|\leq2$ for every $\ell\in[d+j]$.
  For $k=0,1,2$, let $n_k=\#\{\ell\in[d+j]:|\phi^{-1}(\ell)|=k\}$.
  Then
  \begin{align*}
    n_1+2n_2=s, \qquad
    n_0+n_1+n_2=d+j.
  \end{align*}
  If $s=2r$, there is an integer $0\leq p\leq\min(r,j)$ such that
  \begin{align*}
    n_1=2p,\qquad n_2=r-p,\qquad n_0=j-p.
  \end{align*}
  If $s=2r+1$, there is an integer $0\leq p\leq\min(r,j)$ such that
  \begin{align*}
    n_1=2p+1,\qquad n_2=r-p,\qquad n_0=j-p.
  \end{align*}
  Hence $p+n_0=j$ in both cases.

  Fix the partition of $[s]$ formed by the nonempty sets $\phi^{-1}(\ell)$, forgetting their position labels.
  If one of its parts is $\{i,k\}$, the corresponding marked transposition has $b_ib_k$ possible choices.
  If a part is $\{i\}$, it has $b_i(Q-b_i)\leq b_iQ$ possible choices.
  In the latter count, the transposition is allowed to cross another centered block.
  The marked transpositions therefore have at most
  \begin{equation}\label{eq:marked-choices}
    \left(\prod_{t=1}^sb_t\right)Q^{n_1}
  \end{equation}
  choices.

  For fixed marked transpositions, let $q_v$ be the number assigned to one-element parts whose larger endpoint is $v$.
  The larger endpoints of the transpositions corresponding to two-element parts are pairwise distinct because these parts involve disjoint pairs of centered blocks.
  Hence the number of weakly monotone orders of the marked transpositions is at most
  \begin{equation}\label{eq:marked-orders}
    \prod_v(q_v+1)!
    \leq2^{n_1}\prod_vq_v!
    \leq2^{n_1}n_1!.
  \end{equation}

  Let $s=2r$.
  Choose the $n_1=2p$ centered blocks corresponding to one-element parts and pair the remaining blocks.
  By \eqref{eq:marked-choices} and \eqref{eq:marked-orders}, the number of possible marked subwords is at most
  \begin{align*}
    \binom{2r}{2p}(2r-2p-1)!!
    \left(\prod_{t=1}^sb_t\right)Q^{2p}2^{2p}(2p)!
    =L_{2r}2^{3p}\frac{r!}{(r-p)!}Q^{2p}
    \leq L_{2r}(4sQ^2)^p,
  \end{align*}
  since $r=s/2$.

  Let $s=2r+1\geq3$.
  Since each $b_t$ appears in $\binom{s-1}{2}$ triples in \eqref{eq:Lodd}, we have
  \begin{equation}\label{eq:Ls-lower}
    L_s(b_0;b_1,\ldots,b_s)
    =s!!\left(\prod_{t=1}^sb_t\right)
    \left(b_0+\frac{s-1}{6}+\frac{s-1}{2s}\sum_{t=1}^sb_t\right)
    \geq\frac Q3s!!\prod_{t=1}^sb_t.
  \end{equation}
  Choose the $n_1=2p+1$ centered blocks corresponding to one-element parts and pair the remaining blocks.
  By \eqref{eq:marked-choices}, \eqref{eq:marked-orders} and \eqref{eq:Ls-lower}, the number of possible marked subwords is at most
  \begin{align*}
    \binom{2r+1}{2p+1}(2r-2p-1)!!
    \left(\prod_{t=1}^sb_t\right)Q^{2p+1}2^{2p+1}(2p+1)!
    \leq6L_s2^{3p}\frac{r!}{(r-p)!}Q^{2p}
    \leq6L_s(4sQ^2)^p.
  \end{align*}

  The marked subword has length $n_1+n_2=d+p\leq s\leq Q$.
  The remaining $n_0$ letters can be inserted into the $d+p+1$ gaps of this subword.
  Choosing their positions and then arbitrary transpositions gives at most
  \begin{align*}
    \binom{d+p+n_0}{n_0}\binom Q2^{n_0}
    \leq\left((d+p+1)\binom Q2\right)^{n_0}
    \leq(sQ^2)^{n_0},
  \end{align*}
  since $d+p\leq s$ and $(s+1)\binom Q2\leq sQ^2$.
  The ordered marked letters carry their assigned parts of $[s]$.
  Inserting the remaining letters in their chosen positions therefore recovers both $w$ and $\phi$.
  For fixed $p$ the resulting bound is $L_s4^p(sQ^2)^j$ for even $s$, and six times this for odd $s$, since $p+n_0=j$.
  Summing over at most $j+1$ values of $p$ and using $6(j+1)\leq12^j$ for $j\geq1$ proves the claim for $s\geq2$.

  It remains to consider $s\leq1$.
  If $s=0$ and $j\geq1$, then
  \begin{align*}
    |\mathfrak M^\circ(\mathcal D,j)|
    =h_j(1,\ldots,Q-1)
    \leq\left(\sum_{v=1}^{Q-1}v\right)^j
    =\binom Q2^j
    \leq(48Q^2)^j.
  \end{align*}
  If $s=1$ and $b_0=0$, no transposition crosses $B_1$, so both sides of \eqref{eq:block-crossing-bound} vanish.
  If $s=1$ and $b_0>0$, choosing one marked position and then forgetting monotonicity gives, for $j\geq1$,
  \begin{align*}
    |\mathfrak M^\circ(\mathcal D,1+j)|
    \leq L_1(b_0;b_1)(j+1)\binom Q2^j
    \leq L_1(b_0;b_1)Q^{2j}
    \leq L_1(b_0;b_1)(48Q^2)^j.
  \end{align*}
  This proves the claim.
\end{proof}

\begin{corollary}\label{cor:block-uniform-relative}
  Put $Q=b_0+\sum_{t=1}^sb_t\geq1$, $d=\lceil s/2\rceil$ and $D=\max(s,1)Q^2$.
  Assume $L_s>0$ and $N>48D$.
  Then
  \begin{align*}
    H_N(b_0;b_1,\ldots,b_s)
    =L_s(b_0;b_1,\ldots,b_s)N^{-Q-d}(1+\varepsilon_N),
    \qquad
    0\leq\varepsilon_N
    \leq\frac{48D/N}{1-48D/N}.
  \end{align*}
  Thus the relative error tends to zero uniformly whenever $D/N\to0$.
  In particular, $Q=o(\sqrt N)$ suffices for bounded $s$, and $Q^3/N\to0$ suffices for arbitrary block sizes.
\end{corollary}

\begin{proof}
  Apply Proposition~\ref{prop:block-crossing-bound} to \eqref{eq:H-words} and sum the resulting geometric series.
\end{proof}

\subsection{Singleton blocks and the transition}

The singleton coefficient of \cite[Equation~(11)]{CollinsNagatsu2026} is
\begin{equation}
  a_k(N)=H_N(0;\underbrace{1,\ldots,1}_{k}).
\end{equation}
For $r\geq0$ in the even case and $r\geq1$ in the odd case, set
\begin{align*}
  \widetilde a_{2r}(N)=(2r-1)!!N^{-3r},\qquad
  \widetilde a_{2r+1}(N)=\frac{4r}{3}(2r+1)!!N^{-3r-2}.
\end{align*}
Thus $\widetilde a_k(N)$ is the leading term of $a_k(N)$ for every $k\neq1$.
For $k\geq2$ with $k^3/N\to0$, \cite[Proposition~3.3]{CollinsNagatsu2026} gives $a_k(N)/\widetilde a_k(N)=1+O(k^3/N)$.
The recurrence for $a_k(N)$ gives the first correction, and the nonnegative word expansion gives a lower bound for all $2\leq k\leq N$.

\begin{proposition}
  For every fixed $k\geq2$,
  \begin{align}
    \frac{a_k(N)}{\widetilde a_k(N)}
    =1+\frac1N
    \begin{cases}
      \displaystyle\frac29k^3-\frac1{12}k^2-\frac29k,&k\text{ even},\\[5pt]
      \displaystyle\frac2{27}k^3+\frac5{36}k^2-\frac{11}{270}k-\frac{23}{180},&k\text{ odd},
    \end{cases}
    +O_k(N^{-2}).
    \label{eq:singleton-first-correction}
  \end{align}
  If $d=\lceil k/2\rceil$ and $\mathcal D$ has an empty base block and $k$ singleton centered blocks, the coefficient of $N^{-1}$ in \eqref{eq:singleton-first-correction} is $|\mathfrak M^\circ(\mathcal D,d+1)|/L_k(0;1,\ldots,1)$.
\end{proposition}

\begin{proof}
  The recurrence from \cite[Equation~(16)]{CollinsNagatsu2026} reads, for $2\leq k\leq N$,
  \begin{align}
    a_k(N)=\frac{2(k-1)}{N(N-k+1)}a_{k-1}(N)
    +\frac{k-1}{N^2(N-k+1)}a_{k-2}(N),
    \label{eq:ak-recurrence}
  \end{align}
  with $a_0(N)=1$ and $a_1(N)=0$.
  Let $U_r=a_{2r}/\widetilde a_{2r}$ and $V_r=a_{2r+1}/\widetilde a_{2r+1}$ for $r\geq1$, and put $U_0=V_0=1$.
  Dividing \eqref{eq:ak-recurrence} by the leading terms gives, whenever the index on the left is at most $N$,
  \begin{align*}
    U_r&=\frac{N}{N-2r+1}U_{r-1}
    +\frac{4(2r-1)(2r-2)}{3(N-2r+1)}V_{r-1},\\
    V_r&=\frac{3N}{(N-2r)(2r+1)}U_r
    +\frac{N(2r-2)}{(N-2r)(2r+1)}V_{r-1}.
  \end{align*}
  For fixed $r$, write
  \begin{align*}
    \frac{a_{2r}(N)}{\widetilde a_{2r}(N)}=1+\frac{e_r}{N}+O(N^{-2}), \qquad
    \frac{a_{2r+1}(N)}{\widetilde a_{2r+1}(N)}=1+\frac{o_r}{N}+O(N^{-2}).
  \end{align*}
  Equating the coefficients of $N^{-1}$ gives
  \begin{align*}
    e_r-e_{r-1}=\frac{(8r-5)(2r-1)}3,\qquad
    o_r=\frac3{2r+1}e_r+\frac{2r-2}{2r+1}o_{r-1}+2r,
  \end{align*}
  with $e_1=1$ and $o_1=3$.
  Direct summation in the first recurrence and substitution in the second give
  \begin{align*}
    e_r=\frac{16}{9}r^3-\frac13r^2-\frac49r, \qquad
    o_r=\frac{16}{27}r^3+\frac{13}{9}r^2+\frac{124}{135}r+\frac2{45}.
  \end{align*}
  These are the two polynomials in
  \eqref{eq:singleton-first-correction}.
  The interpretation of the coefficient follows from Theorem~\ref{thm:H-words}.
\end{proof}

\begin{corollary}\label{cor:singleton-sharp}
  For $2\leq k\leq N$,
  \[
    \frac{a_k(N)}{\widetilde a_k(N)}-1\ \geq\ \frac{2k^3}{27N}.
  \]
  Consequently $a_k/\widetilde a_k\to1$ holds exactly when $k^3/N\to0$.
  No power $Q^\alpha$ with $\alpha<3$ can replace $\max(s,1)Q^2$ in \eqref{eq:block-crossing-bound} with a constant uniform in the block sizes.
\end{corollary}

\begin{proof}
  Let $p_k$ denote the first correction in \eqref{eq:singleton-first-correction}.
  The nonnegative word expansion \eqref{eq:H-words} gives $a_k/\widetilde a_k-1\geq p_k/N$ throughout $N\geq k$.
  For even $k$,
  \[
    p_k-\tfrac{2}{27}k^3=k\bigl(\tfrac{4}{27}k^2-\tfrac1{12}k-\tfrac29\bigr)\geq0,
  \]
  and for odd $k$ the difference is $\tfrac5{36}k^2-\tfrac{11}{270}k-\tfrac{23}{180}\geq0$.
  The even quadratic in parentheses and the odd quadratic are increasing for $k\geq2$ and positive at $k=2$.
  Corollary~\ref{cor:block-uniform-relative} gives sufficiency.
  Taking $s=Q=k$ and $j=1$ in \eqref{eq:block-crossing-bound} proves sharpness and answers \cite[Remark~3.4]{CollinsNagatsu2026}.
\end{proof}

If $X$ has the gamma distribution with shape $N+1$ and rate one, then $\E X^{-j}=(N-j)!/N!=1/\fall{N}{j}$ for $j\leq N$.
The binomial expansion and \cite[Equation~(12)]{CollinsNagatsu2026} give
\begin{equation}\label{eq:singleton-binomial}
  a_k(N)=\E\bigl((X^{-1}-N^{-1})^k\bigr)
  =\sum_{j=0}^k\binom kj\frac{(-N^{-1})^{k-j}}{\fall{N}{j}}
  \qquad(0\leq k\leq N).
\end{equation}
By \cite[Remark~3.5]{CollinsNagatsu2026}, $a_k(N)=(-1/N)^k M(-k,-N,-N)$, where $M$ is the terminating Kummer polynomial.
Its Laguerre generating function takes the form
\begin{align}
  A_N(z)&=(1-z)^N\exp\!\left(\frac{Nz}{1-z}\right)
  =\exp\!\left(N\sum_{j\geq2}(1-1/j)z^j\right),\nonumber\\
  k!\,[z^k]A_N(z)&=N^k\fall{N}{k}\,a_k(N) \qquad(0\leq k\leq N).
  \label{eq:singleton-gf}
\end{align}
The coefficient of $z^k$ in $\sum_{j\geq0}(Nz)^j(1-z)^{N-j}/j!$ gives \eqref{eq:singleton-binomial} after multiplication by $k!/(N^k\fall{N}{k})$.
In Laguerre notation $[z^k]A_N(z)=L_k^{(-N-1)}(-N)$.

For $u\geq0$ put $x=\tfrac23\sqrt u$ and define the functions
\[
  \Phi_k(u)=
  \begin{cases}
    \cosh x,& k\text{ even},\\
    \sinh(x)/x,& k\text{ odd},
  \end{cases}
  \qquad \Phi_k(0)=1.
\]

\begin{theorem}[The singleton transition]\label{thm:singleton-critical}
  For every fixed $\Lambda>0$, as $N\to\infty$,
  \[
    \sup_{2\leq k\leq \Lambda N^{1/3}}
    \left|\frac{a_k(N)}{\widetilde a_k(N)}-\Phi_k(k^3/N)\right|\longrightarrow0.
  \]
  On each window $0<\delta\leq k^3/N\leq\bar u<\infty$ the error is $O_{\delta,\bar u}(N^{-1/3})$.
  In particular, if $k^3/N\to\lambda\geq0$, the ratio tends to $\cosh(\tfrac23\sqrt\lambda)$ along even values of $k$ and to $\sinh(\tfrac23\sqrt\lambda)/(\tfrac23\sqrt\lambda)$ along odd values $k\geq3$, with value one at zero.
\end{theorem}

\begin{proof}
  Fix $0<\delta\leq u=k^3/N\leq\bar u$.
  Factor $A_N(z)=e^{Nz^2/2}B_N(z)$, put $r=\sqrt{k/N}$ and $x=\tfrac23\sqrt u$.
  For large $N$, $r<1/2$.
  The cubic term of $\log B_N$ at $\pm r$ is $\pm x$, and the remaining terms are $O(Nr^4)=O_{\bar u}(N^{-1/3})$.
  Hence
  \[
    B_N(\pm r)=e^{\pm x}\bigl(1+O_{\bar u}(N^{-1/3})\bigr).
  \]
  On $|z|=r$, termwise differentiation gives $r|(\log B_N)'|+r^2|(\log B_N)''|=O(Nr^3)=O_{\bar u}(1)$.
  Since $B_N$ has nonnegative Taylor coefficients, $|B_N(z)|\leq B_N(r)=O_{\bar u}(1)$ on this circle.
  Hence $r\max_{|z|=r}|B_N'(z)|+r^2\max_{|z|=r}|B_N''(z)|=O_{\bar u}(1)$.
  The series for $A_N$ converges absolutely for $|z|<1$.
  With $W_k=k!/(2^{k/2}\Gamma(1+k/2))$, the estimate in \cite[Lemma~3.3]{Gorodetsky2024} gives
  \[
    \frac{k!\,[z^k]A_N}{W_k N^{k/2}}
    =\frac{e^x+(-1)^ke^{-x}}{2}+O_{\delta,\bar u}(N^{-1/3}),
  \]
  since $1/k=O_\delta(N^{-1/3})$.

  By \eqref{eq:singleton-gf}, passing to $a_k/(W_kN^{-3k/2})$ multiplies this expression by $N^k/\fall{N}{k}=1+O(k^2/N)$.
  For even $k$, $W_k=(k-1)!!$.
  For $k=2j+1$, the odd leading term satisfies
  \[
    \frac{\widetilde a_k}{W_kN^{-3k/2}}
    =\frac{4j\sqrt2}{3\sqrt N}\frac{\Gamma(j+3/2)}{\Gamma(j+1)}
    =x\bigl(1+O(1/k)\bigr)
  \]
  by Stirling's formula.
  Since $x\geq\tfrac23\sqrt\delta$, division gives the claimed rate on the window for both parities.

  Finally, for $k\geq2$ and $u\leq\delta$ with $\delta$ sufficiently small, \cite[Proposition~3.3]{CollinsNagatsu2026} gives $a_k/\widetilde a_k=1+O(u)$ uniformly, while $\Phi_k(u)=1+O(u)$ for both parities.
  Taking $\bar u=\Lambda^3$, then letting $\delta$ decrease to zero, gives the uniform assertion, including bounded $k$.
\end{proof}

\section{Centered moments and Bernoulli comparison}
\label{sec:probabilistic}

\subsection{Pairwise vertex-disjoint monomial blocks}

Assume now that every $E_t$ is a matching and that the edge sets are pairwise vertex-disjoint, meaning that no two of them share a row or a column.
Put $q_t=|E_t|$ and $Q=\sum_tq_t$.
The block sizes $q_t$ are arbitrary.
Equip $\bigcup_tE_t$ with the lexicographic order inherited from $[N]\times[N]$.

For $A\subseteq[T]$, the union $\bigcup_{t\in A}E_t$ is a matching of size $\sum_{t\in A}q_t$.
Thus \eqref{eq:direct} gives
\begin{align*}
  \E\prod_{t=1}^T[Z_t]=H_N(0;q_1,\ldots,q_T).
\end{align*}
The expansion \eqref{eq:H-words} gives nonnegativity.
For $T\geq2$, Proposition~\ref{prop:H-uniform} gives the absolute bound when $\binom{Q}{2}<N$, and Corollary~\ref{cor:block-uniform-relative} gives the relative bound when $48TQ^2<N$, with $D=TQ^2$.
In particular, the relative error tends to zero uniformly when $TQ^2=o(N)$.

\begin{corollary}
  Let the $q_t$ be fixed.
  The moment vanishes for $T=1$.
  If $T=2r$, then
  \begin{align*}
    \E\prod_{t=1}^{2r}[Z_t]
    =(2r-1)!!\left(\prod_{t=1}^{2r}q_t\right)
    N^{-Q-r}+O(N^{-Q-r-1}).
  \end{align*}
  If $T=2r+1\geq3$, then
  \begin{align*}
    \E\prod_{t=1}^{2r+1}[Z_t]
    &=(2r-3)!!\left(\prod_{t=1}^{2r+1}q_t\right)
    \sum_{\substack{I\subseteq[2r+1]\\|I|=3}}
    \left(1+\sum_{t\in I}q_t\right)
    N^{-Q-r-1}
    +O(N^{-Q-r-2}).
  \end{align*}
\end{corollary}

\begin{proof}
  Apply \eqref{eq:H-asymptotic} to $H_N(0;q_1,\ldots,q_T)$ and use \eqref{eq:Leven} and \eqref{eq:Lodd}.
\end{proof}

After relabeling the columns to make the matching diagonal, the cumulant bounds in \cite{Feray2013,Feray2018} and the moment--cumulant formula also give the bound $O(N^{-Q-\lceil T/2\rceil})$ for fixed block sizes.

\subsection{Powers of centered entries and Bernoulli comparison}

All exponents in this subsection are positive integers.
This subsection concerns powers $[s_{ij}]^\ell$ of an entrywise centered variable.
This is different from centering the monomial $s_{ij}^\ell=s_{ij}$ as one block.
For an entry $e=(i,j)$, write $s_e=s_{ij}$.
Let $(X_e)_e$ be independent Bernoulli random variables with parameter $N^{-1}$ and put $[X_e]=X_e-N^{-1}$.

For the probabilities of prescribed sparse submatrices with matching support in the two models, see \cite[Lemma~7]{ChristoMichelen2026}.

For $\ell\geq1$, define, as in \cite[Lemma~5.1]{CollinsNagatsu2026},
\begin{align}
  \alpha_\ell&=\left(1-\frac1N\right)^\ell-\left(-\frac1N\right)^\ell,
  \qquad
  \beta_\ell
  =\frac1N\left(1-\frac1N\right)^\ell+\left(1-\frac1N\right)\left(-\frac1N\right)^\ell.
\end{align}
Then
\begin{align}
  [s_e]^\ell&=\alpha_\ell[s_e]+\beta_\ell
  =\alpha_\ell s_e+\left(-\frac1N\right)^\ell,
  \qquad
  \E\left([X_e]^\ell\right)
  =\beta_\ell.
  \label{eq:power-reduction}
\end{align}

Let $E\subset[N]\times[N]$ be finite and let $\ell_e\geq1$ for $e\in E$.
Put
\begin{align*}
  g_N(E,\ell)&=\E\prod_{e\in E}[s_e]^{\ell_e},
  \qquad
  h_N(E,\ell)
  =\E\prod_{e\in E}[X_e]^{\ell_e}.
\end{align*}

For $E'\subseteq E$, the expectation $\E\prod_{e\in E'}s_e$ is $1/\fall{N}{|E'|}$ if $E'$ is a matching and is zero otherwise.
Expanding \eqref{eq:power-reduction} and using independence of the $X_e$ gives
\begin{align}
  g_N(E,\ell)
  &=\sum_{\substack{E'\subseteq E\\E'\text{ is a matching}}}
  \frac1{\fall{N}{|E'|}}
  \prod_{e\in E'}\alpha_{\ell_e}
  \prod_{e\in E\setminus E'}\left(-\frac1N\right)^{\ell_e},
  \label{eq:power-matching}\\
  h_N(E,\ell)&=\prod_{e\in E}\beta_{\ell_e}.
  \notag
\end{align}

For fixed $E$ and exponents $\ell_e\geq2$, put $m=|E|$.
Since $\alpha_\ell=1+O_\ell(N^{-1})$ and $\beta_\ell=N^{-1}(1+O_\ell(N^{-1}))$, we have $h_N(E,\ell)=N^{-m}(1+O_{E,\ell}(N^{-1}))$.
Every term of \eqref{eq:power-matching} omitting an edge is $O_{E,\ell}(N^{-m-1})$, since each omitted edge has exponent at least two.
If $E$ is a matching, the term $E'=E$ is $N^{-m}(1+O_{E,\ell}(N^{-1}))$, so $g_N(E,\ell)/h_N(E,\ell)\to1$.
Otherwise that term is absent, giving $g_N(E,\ell)=O_{E,\ell}(N^{-m-1})$ and $g_N(E,\ell)/h_N(E,\ell)\to0$.

\begin{theorem}[Comparison with Bernoulli variables]
  \label{thm:uniform-bernoulli-comparison}
  Let $N\geq4$, let $E$ be a matching of size $m$, and let $\ell_e\geq2$ be arbitrary integers.
  Then $h_N(E,\ell)>0$ and
  \begin{equation}\label{eq:bernoulli-domination}
    \frac{g_N(E,\ell)}{h_N(E,\ell)}
    \geq 1+\binom m2\frac{(N-2)^2}{(N-1)^3}.
  \end{equation}
  For every such matching, with an absolute implied constant uniform over the exponents,
  \begin{align}
    \frac{g_N(E,\ell)}{h_N(E,\ell)}
    =\frac{N^m}{\fall{N}{m}}\left(1+O\left(\frac mN\right)\right).
    \label{eq:uniform-bernoulli-ratio}
  \end{align}
  For $m\leq N/2$ and all sufficiently large $N$, also uniformly over the exponents,
  \begin{align}
    \frac{g_N(E,\ell)}{h_N(E,\ell)}
    =\exp\left(\frac{m(m-1)}{2N}+O\left(\frac mN+\frac{m^3}{N^2}\right)\right).
    \label{eq:uniform-bernoulli-log-ratio}
  \end{align}
  For any sequence of such matchings and exponents, the ratio $g_N(E,\ell)/h_N(E,\ell)$ tends to $1$ if and only if $m=o(\sqrt N)$.
  If $m/\sqrt N\to c$ for some $c>0$, the ratio tends to $e^{c^2/2}$.
\end{theorem}

\begin{proof}
  For $N\geq4$ and $\ell\geq2$,
  \begin{align}
    0<\frac{N^{1-\ell}}{\alpha_\ell}
    =\frac{N}{(N-1)^\ell-(-1)^\ell}
    \leq\frac1{N-2}.
    \label{eq:alpha-uniform}
  \end{align}
  For even $\ell$ the denominator is smallest at $\ell=2$, and for odd $\ell$ it is even larger.
  Since $E$ is a matching, every subset of $E$ is a matching.
  Dividing \eqref{eq:power-matching} by its full-support term, using $\fall{N}{m}/\fall{N}{m-r}\leq N^r$ when $r$ edges are omitted, and summing over the omitted set gives
  \begin{align}
    \left|\frac{g_N(E,\ell)}{\fall{N}{m}^{-1}\prod_{e\in E}\alpha_{\ell_e}}-1\right|
    \leq\left(1+\frac1{N-2}\right)^m-1.
    \label{eq:permutation-full-support-bound}
  \end{align}
  Also,
  \begin{align}
    \frac{h_N(E,\ell)}{N^{-m}\prod_{e\in E}\alpha_{\ell_e}}
    =\prod_{e\in E}\left(1+\frac{(-1)^{\ell_e}N^{1-\ell_e}}{\alpha_{\ell_e}}\right).
    \label{eq:bernoulli-full-support-product}
  \end{align}
  Write $P$ and $B$ for the normalized quantities in \eqref{eq:permutation-full-support-bound} and \eqref{eq:bernoulli-full-support-product}, respectively, and put $t=1/(N-2)$.
  Then $|P-1|,|B-1|\leq(1+t)^m-1=O(m/N)$, since $mt\leq2$.
  Also $B\geq(1-t)^m\geq e^{-2mt}\geq e^{-4}$, as $t\leq1/2$.
  Hence $P/B=1+O(m/N)$ with an absolute constant, which gives \eqref{eq:uniform-bernoulli-ratio}.

  Suppose now that $m\leq N/2$.
  For all sufficiently large $N$, the right-hand side of \eqref{eq:permutation-full-support-bound} is bounded by a constant smaller than one.
  Taking logarithms in \eqref{eq:permutation-full-support-bound} and \eqref{eq:bernoulli-full-support-product} therefore gives an error $O(m/N)$.
  Finally,
  \begin{align*}
    \log\frac{N^m}{\fall{N}{m}}
    =-\sum_{j=0}^{m-1}\log\left(1-\frac jN\right)
    =\frac{m(m-1)}{2N}+O\left(\frac{m^3}{N^2}\right),
  \end{align*}
  which proves \eqref{eq:uniform-bernoulli-log-ratio} and the limits for $m/\sqrt N\to c$ with $c\geq0$.

  For \eqref{eq:bernoulli-domination}, relabeling rows and columns identifies the centered moment on a $k$-edge submatching with $a_k(N)$ in \cite[Equation~(11)]{CollinsNagatsu2026}.
  Using $a_0(N)=1$, expand \eqref{eq:power-reduction} to obtain
  \begin{align*}
    \frac{g_N(E,\ell)}{h_N(E,\ell)}=\sum_{A\subseteq E}a_{|A|}(N)\prod_{e\in A}\frac{\alpha_{\ell_e}}{\beta_{\ell_e}}.
  \end{align*}
  For $N\geq4$, each $\beta_\ell$ is positive by \eqref{eq:alpha-uniform} and $\beta_\ell=\alpha_\ell/N+(-1/N)^\ell$.
  The same identity gives $N\beta_\ell/\alpha_\ell\leq1+1/(N-2)$, hence $\alpha_\ell/\beta_\ell\geq N(N-2)/(N-1)$.
  By \cite[Proposition~3.3]{CollinsNagatsu2026}, $a_k(N)\geq0$ for $0\leq k\leq N$.
  Keeping the empty set and the pairs, and using $a_2(N)=1/(N^2(N-1))$, proves \eqref{eq:bernoulli-domination}.
  It also shows that convergence of the ratio to one forces $m=o(\sqrt N)$.
\end{proof}

For a matching of positive density, the terms omitting an edge can contribute at the same order as the full-matching term in \eqref{eq:power-matching}.
For example, take every $\ell_e=2$.
Here $\alpha_2=1-2/N$, so the sum of the $m$ terms omitting exactly one edge, divided by the full-matching term, equals
\[
  \frac{m(N-m+1)}{N^2\alpha_2}
  =\frac{m(N-m+1)}{N(N-2)}.
\]
This tends to $1/4$ when $m/N\to1/2$.

\begin{corollary}
  Let $p=p(N)\geq2$ be an integer and let $m=m(N)\leq N$.
  If $(m^2+pm)/N\to0$, then
  \begin{align*}
    \E\prod_{i=1}^m[s_{ii}]^p
    =N^{-m}\left(1+O\left(\frac{m^2+pm}{N}\right)\right).
  \end{align*}
  In particular, the sufficient condition $pm^3/N\to0$ in \cite[Remark~7.1]{CollinsNagatsu2026} can be replaced by $(m^2+pm)/N\to0$.
\end{corollary}

\begin{proof}
  The identity is immediate when $m=0$, so assume $m\geq1$.
  Here $m^2/N\to0$, so $\frac{N^m}{\fall{N}{m}}(1+O(m/N))=1+O(m^2/N)$ by expanding the logarithm of the falling factorial.
  This is the ratio in Theorem~\ref{thm:uniform-bernoulli-comparison}.
  Also $p/N\to0$, and hence
  \begin{align*}
    N\beta_p=\left(1-\frac1N\right)^p+(N-1)\left(-\frac1N\right)^p
    =1+O\left(\frac pN\right).
  \end{align*}
  Raising this identity to the $m$-th power gives the additional error
  $O(pm/N)$.
\end{proof}

\begin{corollary}\label{cor:double-cycle}
  Let $\underline S=(s_{ij}-1/N)$ and $\underline X=(X_{ij}-1/N)$.
  In each expected unnormalized trace of the $2m$-th power, let $C_S$ and $C_X$ denote the contributions of walks traversing a directed cycle on $m$ distinct vertices twice in the same order.
  For $1\leq m\leq N$ and $N\geq4$,
  \[
    C_X=\frac{\fall{N}{m}}{N^m}(1-N^{-1})^m,\qquad
    C_S=(1-N^{-1})^m\bigl(1+O(m/N)\bigr).
  \]
  In particular, if $m/\sqrt N\to c\in[0,\infty)$, then $C_S\to1$ and $C_X\to e^{-c^2/2}$.
\end{corollary}

\begin{proof}
  A term of $\operatorname{Tr}(\underline S^{\,2m})$ in this class has index sequence $i_1,\ldots,i_m,i_1,\ldots,i_m$, with the first $m$ indices distinct.
  The starting vertex is distinguished, giving $\fall{N}{m}$ terms.
  The $m$ edges $(i_j,i_{j+1})$, with $i_{m+1}=i_1$, form a matching, each with exponent two.
  Since $\beta_2=N^{-1}(1-N^{-1})$, independence gives $C_X$, and \eqref{eq:uniform-bernoulli-ratio} gives $C_S$.
  The limits follow by expanding $\log(\fall{N}{m}/N^m)$.
\end{proof}

In the notation of \cite[Proposition~22]{BordenaveCollins2019}, take a single uniform permutation color and center all $2m$ factors.
These walks have $m$ distinct consistent edges, all of multiplicity two.
For $2m\leq\sqrt N$, the cited estimate is $O(N^{-m})$ per labeling.
Multiplying by the $\fall{N}{m}$ ordered injective labelings gives an $O(1)$ bound on the total contribution at logarithmic lengths.
Corollary~\ref{cor:double-cycle} gives $1+O(m/N)$ for this class of walks and thereby identifies its leading constant.

\section{Conflicting and overlapping indices}
\label{sec:nongeneric}

Proposition~\ref{prop:direct} applies to arbitrary $K$, including $K>N$.
For a fixed configuration, we use the conflict graph and the incidence data to express the moment as a rational function of $N^{-1}$.
Throughout the section each $E_t$ is a matching, since an internal conflict makes the centered moment zero.

\subsection{Conflict graph and incidence data}

Define the \emph{conflict graph} $G$ on $[T]$ by joining $t$ and $t'$ when $E_t\cup E_{t'}$ is not a matching.
Equivalently, the two blocks contain distinct matrix entries sharing a row or sharing a column.
Repeated copies of the same matrix entry do not create a conflict.
For $A\subseteq[T]$,
\begin{align*}
  \bigcup_{t\in A}E_t\text{ is a matching}
  \quad\Longleftrightarrow\quad A\in\mathcal I(G),
\end{align*}
where $\mathcal I(G)$ is the set of independent sets of $G$.

To see why the overlaps also matter, compare two singleton blocks both containing $(1,1)$ with two containing $(1,1)$ and $(2,2)$, respectively.
Both conflict graphs have two isolated vertices.
For $N\geq2$, their moments are
\[
  \E\bigl([s_{11}]^2\bigr)=\frac{N-1}{N^2},\qquad
  \E\bigl([s_{11}][s_{22}]\bigr)
  =\frac{1}{\fall{N}{2}}-\frac{1}{N^2}=\frac{1}{N^2(N-1)}.
\]
For each distinct matrix entry $e\in\bigcup_{t=1}^TE_t$, put
$V_e=\{t\in[T]:e\in E_t\}$ and retain the indexed family $\mathcal O=(V_e)_{e\in\cup_tE_t}$ of incidence data.
Distinct entries may give the same set $V_e$, and their multiplicity is retained in $\mathcal O$.
Put
\begin{align}
  q_t&=|E_t|,\qquad Q=\sum_{t=1}^Tq_t,\nonumber\\
  q(A)&=\left|\bigcup_{t\in A}E_t\right|,\qquad
  \omega(A)=\sum_{t\in A}q_t-q(A)
  =\sum_e\left(|A\cap V_e|-1\right)_+ .
  \label{eq:overlap-excess}
\end{align}
Thus $\omega(A)$ is the number of entries lost when repeated copies are collapsed inside the selected blocks.

In \eqref{eq:direct}, the surviving terms are indexed by $A\in\mathcal I(G)$, for which $q(A)\leq N$.
Each block also satisfies $q_t\leq N$.
Using \eqref{eq:overlap-excess} gives
\begin{align}
  \E\prod_{t=1}^T[Z_t]&=\sum_{A\in\mathcal I(G)}(-1)^{T-|A|}\frac{1}{\fall{N}{q(A)}}\prod_{t\notin A}\frac{1}{\fall{N}{q_t}}\notag\\
  &=N^{-Q}\sum_{A\in\mathcal I(G)}(-1)^{T-|A|}N^{\omega(A)}F(q(A),N^{-1})\prod_{t\notin A}F(q_t,N^{-1}).\label{eq:conflict-normalized}
\end{align}
Thus $G$ and $\mathcal O$ determine the moment for every $N$ for which the configuration is defined.

\subsection{The first nonzero coefficient}

Define
$\Delta=\max_{A\in\mathcal I(G)}\omega(A),$
and the rational function
\begin{align}\label{eq:incidence-polynomial}
  P_{G,\mathcal O}(z)=\sum_{A\in\mathcal I(G)}(-1)^{T-|A|}z^{\Delta-\omega(A)}F(q(A),z)\prod_{t\notin A}F(q_t,z).
\end{align}
If $P_{G,\mathcal O}$ is not identically zero, put
\begin{align*}
  \nu=\operatorname{ord}_{z=0}P_{G,\mathcal O}(z),\qquad
  \gamma=[z^\nu]P_{G,\mathcal O}(z).
\end{align*}

\begin{proposition}
  Fix $G$ and $\mathcal O$.
  For every $N$ for which the configuration is defined, the moment is $N^{-Q+\Delta}P_{G,\mathcal O}(N^{-1})$.
  It vanishes for all such $N$ if and only if $P_{G,\mathcal O}\equiv0$.
  Otherwise, as $N\to\infty$,
  \begin{align*}
    \E\prod_{t=1}^T[Z_t]=\gamma N^{-Q+\Delta-\nu}(1+O(N^{-1})).
  \end{align*}
  The constant term is
  \begin{align}\label{eq:top-overlap-characteristic}
    P_{G,\mathcal O}(0)=\sum_{\substack{A\in\mathcal I(G)\\\omega(A)=\Delta}}(-1)^{T-|A|}.
  \end{align}
  If $P_{G,\mathcal O}(0)\neq0$, then $\nu=0$ and $\gamma=P_{G,\mathcal O}(0)$.
\end{proposition}

\begin{proof}
  Factoring out $N^\Delta$ in \eqref{eq:conflict-normalized} gives the finite-$N$ identity.
  Clearing the denominators in \eqref{eq:incidence-polynomial} gives a polynomial numerator over a product of factors $1-jz$.
  These factors are nonzero at $z=N^{-1}$ for each admissible $N$, since $q(A),q_t\leq N$.
  The fixed configuration is defined for all sufficiently large $N$, so the numerator vanishes at all admissible $N^{-1}$ exactly when it is identically zero.

  If the numerator is nonzero, its lowest nonzero term is $\gamma z^\nu$, since the denominator has constant term $1$.
  This gives the asymptotic formula.
  Finally, $F(q,0)=1$, so only sets with $\omega(A)=\Delta$ contribute at $z=0$, giving \eqref{eq:top-overlap-characteristic}.
\end{proof}

\begin{example}\label{ex:overlap-cancellation}
  Consider $\E\bigl([s_{11}]^2[s_{22}][s_{12}]\bigr)$ as four singleton positions, the first two equal to $(1,1)$.
  Position~4 conflicts with each of the first three.
  Here $Q=4$ and $\Delta=1$, attained by $\{1,2\}$ and $\{1,2,3\}$ with opposite signs.
  To compute the next term, group the independent subsets of $\{1,2,3\}$ by size and include the singleton $\{4\}$.
  Formula~\eqref{eq:incidence-polynomial} becomes
  \[
    P_{G,\mathcal O}(z)=1-F(2,z)+z\bigl(-3+2F(2,z)\bigr)
    =\frac{-2z+3z^2}{1-z}.
  \]
  Thus $\nu=1$, $\gamma=-2$, and the moment is $-(2N-3)/(N^4(N-1))$.
\end{example}

\begin{remark}
  Since $\omega$ is nondecreasing under inclusion, $\mathcal I_{<\Delta}(G):=\{A\in\mathcal I(G):\omega(A)<\Delta\}$ is a subcomplex of the independence complex $\mathcal I(G)$, and
  $P_{G,\mathcal O}(0)=(-1)^{T+1}\widetilde\chi(\mathcal I(G),\mathcal I_{<\Delta}(G)).$
  Here $\widetilde\chi$ is the reduced relative Euler characteristic, the sum of $(-1)^{|A|-1}$ over faces in the first complex but not the second, including the empty face with sign $-1$ when it occurs.
  For $\Delta=0$, the second complex is void.
\end{remark}

\begin{remark}
  For pairwise vertex-disjoint blocks, the moment is nonnegative by \eqref{eq:H-words}.
  For general matching blocks, the leading coefficient can have either sign.
  For distinct singleton positions, where $\Delta=0$, formula~\eqref{eq:top-overlap-characteristic} gives $-1$ for the two entries $(1,1),(1,2)$, $2$ for the three entries $(1,1),(1,2),(1,3)$, and $0$ for $(1,1),(2,2)$.
  Example~\ref{ex:overlap-cancellation} shows how a repeated entry can make the maximal-overlap term vanish even when $\Delta>0$.
  For $N\geq K$, the terms of \eqref{eq:block-wg} can likewise have different signs as $(\sigma,\tau)$ varies.
\end{remark}

\subsection{Distinct singleton entries}

For distinct singleton entries, $q_t=1$, $\omega=0$, and $\Delta=0$.
Writing the independence polynomial as $I_G(x)=\sum_{A\in\mathcal I(G)}x^{|A|}=\sum_j i_jx^j$, Equation~\eqref{eq:incidence-polynomial} becomes
\begin{align}
  P_{G,\mathcal O}(z)=(-1)^T\sum_j i_j(-1)^jF(j,z),\qquad
  P_{G,\mathcal O}(0)=(-1)^TI_G(-1).
  \label{eq:independence-leading}
\end{align}
Derivatives at $-1$ also determine all subsequent coefficients.

\begin{proposition}
  Let $u_{g,k}$ count weakly monotone transposition words of length $g$ on $[k]$ whose endpoints cover $[k]$, with $u_{0,0}=1$ and $u_{g,0}=0$ for $g\geq1$.
  Then
  \begin{align}
    [z^g]P_{G,\mathcal O}(z)
    =(-1)^T\sum_{k=0}^{2g}\frac{u_{g,k}}{k!}(-1)^kI_G^{(k)}(-1).
    \label{eq:derivative-coefficient}
  \end{align}
\end{proposition}

\begin{proof}
  A word of length $g$ has at most $2g$ endpoints.
  Grouping words on $[j]$ by their endpoint sets gives
  \begin{align*}
    [z^g]F(j,z)=h_g(1,\ldots,j-1)=\sum_{k=0}^{2g}\binom{j}{k}u_{g,k}.
  \end{align*}
  Substitute this into \eqref{eq:independence-leading} and use $\sum_j i_j(-1)^j\binom{j}{k}=(-1)^kI_G^{(k)}(-1)/k!$.
\end{proof}

For the bipartite support graph $H$, the conflict graph is its line graph, so $I_G$ is the rook polynomial $\mathcal R_H(x)=\sum_j r_j(H)x^j$, where $r_j(H)$ counts $j$-edge matchings \cite[Section~2.3]{Stanley_MR1442260}.
Let $Y$ count the hits of the random permutation on the board $E(H)$ and put $m=|E(H)|$.
Applying the hit-polynomial identity in \cite{KaplanskyRiordan1946} at $1-N$ gives the formula below, since $\prod_e[s_e]=(-1/N)^m(1-N)^Y$.
Equivalently, use \eqref{eq:power-matching} with $\ell_e=1$ to obtain
\begin{align}\label{eq:hit-formula}
  \E\prod_{e\in E(H)}[s_e]=(-1)^mN^{-m}\sum_{j=0}^{\deg\mathcal R_H}(-1)^jr_j(H)\frac{N^j}{\fall{N}{j}}.
\end{align}

\begin{corollary}
  Fix a board $H$ and expand its rook polynomial as $\mathcal R_H(x)=\sum_{j\geq q}c_j(x+1)^j$, where $c_q\ne0$ and $c_j=0$ beyond its degree.
  The moment is $O_H(N^{-m-\lceil q/2\rceil})$, with coefficient
  \[
    (-1)^m
    \begin{cases}
      (q-1)!!\,c_q,&q\text{ even},\\[3pt]
      q!!\bigl(c_{q+1}-\tfrac{2(q-1)}3 c_q\bigr),&q\text{ odd}.
    \end{cases}
  \]
  Thus the bound is attained for every even $q$, including $q=0$.
  For odd $q$, the moment gains at least one further power of $N^{-1}$ exactly when $c_{q+1}=2(q-1)c_q/3$.
\end{corollary}

\begin{proof}
  In \eqref{eq:derivative-coefficient}, $\mathcal R_H^{(k)}(-1)/k!=c_k$ vanishes for $k<q$.
  The first possible word length is $g=\lceil q/2\rceil$.
  For $q=2g$ only $u_{g,2g}=(2g-1)!!$ contributes, since a covering word must pair all its endpoints.
  For $q=2g-1$, the only possible endpoint counts are $q$ and $q+1$.
  The shortest singleton words of Proposition~\ref{prop:shortest-words} give
  \[
    u_{g,q+1}=q!!,\qquad u_{g,q}=\tfrac{2(q-1)}3\,q!! .
  \]
  For $q=1$ the second count is zero because there is no transposition on one point.
  Substitution proves the formula, and analyticity at zero gives the additional power when the coefficient vanishes.
\end{proof}

For instance, the board $(1,1),(1,2),(1,3),(2,1),(3,4)$ has rook polynomial $(1+x)(1+4x+2x^2)=-(x+1)+2(x+1)^3$.
Here $q=1$ and $c_2=0$.
Formula~\eqref{eq:hit-formula} gives $8/(N^5(N-1)(N-2))$, of order $N^{-7}$.

\paragraph*{Open questions.}
For growing supports with conflicts, it remains to identify incidence conditions under which the first surviving coefficient controls the moment uniformly.
For matching supports with mixed exponents including one, the independent centered moment vanishes.
When does the first nonzero term obtained by fixing the support and exponents give a uniform relative approximation to the permutation moment as the support grows?
For monomial blocks, the dependence on $\max(s,1)Q^2$ also leaves open how sharply the relative error can be predicted from the individual block sizes.

\section*{Acknowledgements}

B.C. acknowledges support from the Ministry of Education, Culture, Sports, Science and Technology (MEXT) through SPReaD (Supporting Pioneering Research through AI for 1,000 Discovery challenges).
M.N. acknowledges support from JST SPRING, Grant Number JPMJSP2110.
Y.C. acknowledges support from a Mitacs Globalink Research Award (IT46751; funding application FR150821), jointly offered by Mitacs and the Fonds de recherche du Québec -- Nature et technologies (FRQNT), and from a Canada Graduate Research Scholarship -- Master's (CGRS M) from the Natural Sciences and Engineering Research Council of Canada (NSERC).

This project began during Y.C.'s long-term visit to Kyoto.
During the final stages of preparation of the manuscript, the authors used large language models for selected symbolic computations and checks.
OpenAI Codex also assisted with proof development and computational verification, and Anthropic's Claude with numerical checks, exposition, and preparation of the \LaTeX{} source.
The authors take full responsibility for the content.

\bibliographystyle{alpha}
\bibliography{ref}

\end{document}